\documentclass[11pt,reqno]{amsart}
\usepackage[a4paper,textwidth=144mm,textheight=231mm,centering]{geometry}
\usepackage[T1]{fontenc}
\usepackage{lmodern,amssymb,microtype}
\usepackage[hidelinks,pdfencoding=auto]{hyperref}
\hypersetup{
  pdftitle={Kolmogorov complexity of prime ratios and the prime number theorem},
  pdfauthor={Liang Yu},
  pdfkeywords={prime number theorem, Kolmogorov complexity, Martin-Lof randomness,
               Liouville function, sieve methods}}
\newtheorem{theorem}{Theorem}[section]
\newtheorem{lemma}[theorem]{Lemma}
\newtheorem{proposition}[theorem]{Proposition}
\theoremstyle{remark}
\newtheorem{remark}[theorem]{Remark}
\numberwithin{equation}{section}
\newcommand{\E}{\mathbb E}
\newcommand{\Q}{\mathbb Q}
\newcommand{\R}{\mathbb R}

\newcommand{\Primes}{\mathcal P}
\newcommand{\one}{\mathbf 1}
\newcommand{\eps}{\varepsilon}
\newcommand{\res}{\mathbin{\upharpoonright}}
\newcommand{\bits}{2^{\mathbb N}}
\newcommand{\val}{\operatorname{val}}
\newcommand{\doi}[2]{\href{https://doi.org/#1}{\emph{#2}}}

\begin{document}
\title[Prime ratios and the prime number theorem]
{Kolmogorov complexity of prime ratios\\ and the prime number theorem}
\author{Liang Yu}
\address{School of Mathematics, Nanjing University, Nanjing, China}
\email{yuliang.nju@gmail.com}
\date{}

\begin{abstract}
We prove the prime number theorem by studying limits of rescaled
Liouville averages. For each oracle we choose ratios of primes that
converge to a multiplicative period whose fractional part is
Martin-L\"of random relative to that oracle. Two such periods have
incommensurable logarithms if the second is chosen relative to the
first. This forces the limiting average to vanish.

We also study the prefixes of $q/p-1$ for primes $p<q$ in
$[2^j,2^{j+1})$. Let $p$ be the least prime in the interval and
let $(h_j)$ be a nondecreasing sequence of nonnegative integers.
If $\sum_j 2^{-h_j}/j$ diverges, then for every oracle there are
infinitely many $j$ admitting a $q$ with bounded deficiency through
$j+h_j$ bits relative to that oracle. If the series converges, one
oracle rules out every fixed deficiency bound. When both primes vary,
an arbitrarily large proportion of pairs have bounded deficiency
through $(2-\eps)j$ bits for each fixed $0<\eps<1$.
\end{abstract}
\maketitle

\section{Introduction}

How can Kolmogorov complexity enter a proof of the prime number
theorem? One way to obtain information about primes is to describe
an incompressible integer by its factorization. Li and Vit\'anyi
\cite[\S4, pp.~221--222]{LV} give examples of this argument, including
Berman's bound $p_n=O(n\log^2 n)$ for infinitely many $n$, where
$p_n$ is the $n$th prime. The question of reaching the prime number theorem by a complexity
argument was raised explicitly on MathOverflow \cite{MO}.

We use the bits of a prime ratio to select two scales at which to
compare Liouville averages. To select the ratio we need only Euler's
lower bound for the sum of reciprocal primes and an upper bound for
the number of primes in an interval. We prove both estimates below.

\begin{theorem}[Prime number theorem]\label{thm:pnt}
If $\pi(x)$ is the number of primes at most $x$, then
\[
                         \pi(x)\sim\frac{x}{\log x}.
\]
\end{theorem}

Let $\lambda$ be the completely multiplicative function with
$\lambda(p)=-1$ at every prime. If its mean fails to tend to zero,
a compactness argument produces a continuous function $F$ with
$F(1)\ne0$ of the form
\[
             F(u)=\lim_{i\to\infty}\frac{u}{N_i}
                            \sum_{n\le N_i/u}\lambda(n)
             \qquad(u>0).
\]
Centering the divisibility indicators for the primes $\Primes$ gives
\begin{equation}\label{eq:bessel}
 \sum_{p\in\Primes}\frac{|F(pu)+F(u)|^2}{p-1}
                  \le 1-|F(u)|^2 .
\end{equation}
For each fixed $u$ and each
positive tolerance, the primes for which $F(pu)$ differs from
$-F(u)$ by more than the tolerance have finite reciprocal sum.

Suppose we choose $p_i<q_i<2p_i$ so that both dilations reverse the
sign of $F$ in the limit at every fixed argument. If $q_i/p_i\to d$,
uniform continuity in the logarithmic variable gives
\[
          -F(du)=\lim_i F(p_i du)=\lim_i F(q_i u)=-F(u).
\]
Thus $d$ is a multiplicative period. We can choose the pairs so that
$d-1$ is random relative to any oracle specified in advance. After
finding one period, we use its binary expansion as an oracle to find
a second period. The two logarithms have irrational ratio.

\subsection*{Relation to earlier work}
The elementary proofs of Selberg \cite{Selberg} and Erd\H{o}s
\cite{Erdos} use Selberg's symmetry formula. In particular,
Erd\H{o}s \cite[p.~375, (2)]{Erdos} obtained a lower bound of order
$x/\log x$ for the number of primes in $(x,(1+c)x]$ for each fixed
$c>0$. Our selection argument uses no such local lower bound.
Hildebrand \cite{Hil} gave a proof by the large sieve.
For the second-moment approach to prime dilations, see McNamara
\cite[Proposition~2.2 and Corollary~2.4]{McN} and Tao
\cite[Corollary~7, Exercise~8 and Lemma~14]{Tao9}.
McNamara \cite[Proposition~2.8]{McN} compares a prime with a
nearby product of two primes. We compare two primes and retain their
limiting ratio. Richter \cite[Theorem~1.1]{Ric} obtains Liouville
cancellation from invariance in the mean under a unit shift of the
number of prime factors counted with multiplicity.

Sections~\ref{sec:selection}--\ref{sec:conversion} contain the proof of
Theorem~\ref{thm:pnt}. The last two sections study how long an
incompressible prefix one can obtain. Theorem~\ref{thm:fixed} gives
a divergence criterion with one specified denominator in each block.
For example, take the least prime $p$ in $[2^j,2^{j+1})$.
For every oracle and infinitely many $j$ there is a larger prime $q$
in the same block for which the first
$j+\lfloor\log_2\log_2 j\rfloor$ bits of $q/p-1$ have bounded
randomness deficiency at every prefix. Theorem~\ref{thm:both} shows that varying both primes almost doubles
the attainable length.

Related questions about ratios of primes include metric
approximation by such ratios, studied by Harman \cite[p.~364]{Harman}, and
the logarithmically weighted count for a prescribed digit of a
quotient, studied by Gambini, Tonon and Zaccagnini
\cite[Theorem~2.2]{GTZ}. Here we control all prefixes up to a length
that grows with the block.

\section{Selecting prime ratios}\label{sec:selection}

Write $\Primes_j=\Primes\cap[2^j,2^{j+1})$ for $j\ge2$. If
$p,q\in\Primes_j$ and $p<q$, let $Y_{p,q}$ be the binary expansion
of $q/p-1$. This expansion is unique since the reduced denominator
is the odd prime $p$. Write $Y\res m$ for the first $m$ bits of
$Y\in\bits$ and $\val(Y)=\sum_{i\ge1}Y(i)2^{-i}$.
A prefix of length $m$ specifies a half-open dyadic interval of
length $2^{-m}$, which includes its left endpoint.
All unmarked logarithms are natural.

\subsection*{Complexity}
Fix an optimal prefix-free oracle machine. For an oracle $Z\in\bits$,
$K^Z(\sigma)$ is the length of a shortest program that prints the
binary string $\sigma$ using $Z$. We also use $K^Z(\sigma\mid j)$
when the integer $j$ is supplied as an auxiliary input. Optimality
is uniform in the oracle and the auxiliary input. For either
complexity $K_*$, with all auxiliary data fixed, we have
\begin{equation}\label{eq:kraft}
                 \sum_\sigma 2^{-K_*(\sigma)}\le1.
\end{equation}
Indeed, shortest programs, one per output, generate disjoint binary
cylinders. For an integer $c\ge0$, put
\[
 \mathcal B_m=\{\sigma\in\{0,1\}^m:K_*(\sigma)<m-c\},
 \qquad a_m=2^{-m}|\mathcal B_m|.
\]
Thus a bad prefix is one whose deficiency $m-K_*(\sigma)$ exceeds $c$.
By \eqref{eq:kraft},
\begin{equation}\label{eq:bad}
 \sum_{m\ge1}a_m\le
     2^{-c}\sum_{m\ge1}\sum_{\sigma\in\mathcal B_m}2^{-K_*(\sigma)}
     \le2^{-c}.
\end{equation}
The relativized Levin--Schnorr theorem characterizes Martin-L\"of
randomness relative to $Z$ by the inequalities
$K^Z(Y\res m)\ge m-O(1)$ for all $m$
\cite[\S3.4, p.~122, relativization of Theorem~3.2.9]{Nies}.
We use these inequalities directly. In particular, a sequence
computable from $Z$ cannot satisfy them, since a self-delimiting
description of $m$ uses at most $2\log_2(m+1)+O(1)$ bits.

\subsection*{Two elementary prime estimates}
Euler's product argument gives
\begin{equation}\label{eq:euler}
                    \sum_{p\le x}\frac1p\ge\log\log x-O(1)
                    \qquad(x\ge3).
\end{equation}
In fact $\prod_{p\le x}(1-1/p)^{-1}\ge\sum_{n\le x}1/n\ge\log x$.
Take logarithms and sum the errors in
$-\log(1-1/p)=1/p+O(p^{-2})$.

We record the weights in the elementary Selberg upper-bound sieve
for reuse in Section~\ref{sec:both}. For the general method and the
Brun--Titchmarsh inequality see Ford
\cite[\S4, Theorems~4.1 and~4.2]{Ford}.

\begin{lemma}\label{lem:sieve}
For every integer $D\ge2$ there are real numbers $b_d$, $1\le d\le D$,
with $b_1=1$, $|b_d|\le d$, and
\begin{equation}\label{eq:quad}
       \sum_{d,e\le D}\frac{b_db_e}{[d,e]}
       =\frac1{G_D},\qquad
       G_D=\sum_{r\le D}\frac{\mu^2(r)}{\varphi(r)}
                     \ge\log(D+1).
\end{equation}
Here $[d,e]$ denotes the least common multiple, $\mu$ the M\"obius
function and $\varphi$ Euler's totient. Every interval of length
$H\ge1$ contains $O(H/\log(2H))$ primes.
\end{lemma}

\begin{proof}
The sum of $1/n$ over all integers whose distinct prime factors
have product $r$, for $r$ squarefree, is
$\prod_{p\mid r}(p-1)^{-1}=1/\varphi(r)$. Grouping the terms of
$\sum_{n\le D}1/n$ this way gives the lower bound for $G_D$. Put
\[
 y_r=\frac{\mu(r)}{G_D\varphi(r)},\qquad
 b_d=d\sum_{\substack{r\le D\\ d\mid r}}\mu(r/d)y_r .
\]
Then $b_1=1$ and $\sum_{r\le D}|y_r|=1$. By M\"obius inversion,
$\sum_{d\le D,\,r\mid d}b_d/d=y_r$. Expanding
$\gcd(d,e)=\sum_{r\mid d,\,r\mid e}\varphi(r)$ proves
\[
         \sum_{d,e\le D}\frac{b_db_e}{[d,e]}
            =\sum_{r\le D}\varphi(r)y_r^2=G_D^{-1}.
\]
The nonnegative function
\begin{equation}\label{eq:weight}
                   P_D(n)=\left(\sum_{\substack{d\le D\\d\mid n}}
                            b_d\right)^2
\end{equation}
equals one at each prime greater than $D$. In an interval $I$ of
length $H$, counting multiples of $[d,e]$ gives
\[
 \sum_{n\in I\cap\mathbb Z}P_D(n)
       =\frac{H}{G_D}+O\left(\left(\sum_{d\le D}|b_d|\right)^2\right)
       =\frac{H}{G_D}+O(D^4).
\]
For large $H$ take $D=\lfloor H^{1/8}\rfloor$ and add the at most $D$
smaller primes. The bounded range of $H$ follows by enlarging the
constant.
\end{proof}

\begin{lemma}[Selection of ratios]\label{lem:select}
There is a constant $c$ such that the following holds. Let
$G\subseteq\Primes$ satisfy
\begin{equation}\label{eq:deletion}
                       \sum_{p\in\Primes\setminus G}\frac1p<\infty .
\end{equation}
For every oracle $Z$ there are arbitrarily large $j$ and primes
$p<q$ in $G\cap\Primes_j$, with $p=\min(G\cap\Primes_j)$, such that
\[
             K^Z(Y_{p,q}\res m)\ge m-c
               \qquad(1\le m\le\lfloor j/2\rfloor).
\]
\end{lemma}

\begin{proof}
By \eqref{eq:euler} and \eqref{eq:deletion},
\begin{equation}\label{eq:mass}
 \sum_{j=2}^{J}\ \sum_{q\in G\cap\Primes_j}\frac1q
                              \ge\log J-O_G(1).
\end{equation}
Infinitely many blocks therefore have reciprocal sum at least $1/(2j)$.
In each such block fix the least available prime $p$. A prescribed
prefix of $Y_{p,q}$ of length $m$ restricts $q$ to an interval of
length $p2^{-m}$. For $m\le j/2$ this is at least $\sqrt p$.
By Lemma~\ref{lem:sieve}, and since $1/q\le1/p$, the reciprocal
sum of the corresponding numerators is at most $C2^{-m}/j$ for an
absolute $C$.

Taking $K_*=K^Z$ in \eqref{eq:bad} and summing over all forbidden
prefixes costs at most $C2^{-c}/j$. Choose $c$ so this is less than
$1/(4j)$. The first prime itself costs at most $2^{-j}$, so a
suitable $q$ remains in every sufficiently large block of the stated
kind. No effectiveness assumption on $G$ is involved.
\end{proof}

\section{Prime dilations and random periods}\label{sec:period}

Let $S(0)=0$ and $S(N)=\sum_{n\le N}\lambda(n)$ at positive integers.
Interpolate $S$ linearly and write $A(x)=S(x)/x$ for $x>0$.
Since $S$ is $1$-Lipschitz and $|S(x)|\le x$, we have
\begin{equation}\label{eq:mod}
       |A(x)-A(y)|\le 2(y-x)/y\le2\log(y/x)
                      \qquad(0<x\le y).
\end{equation}

\begin{proposition}\label{prop:limit}
If $A(x)$ does not tend to zero, there exist integers $N_i\to\infty$
such that $F(u)=\lim_i A(N_i/u)$ exists for every $u>0$ and
$F(1)\ne0$. The function $F$ satisfies \eqref{eq:bessel} and
\begin{equation}\label{eq:lip}
                    |F(u)-F(v)|\le2|\log(u/v)|
                     \qquad(u,v>0).
\end{equation}
\end{proposition}

\begin{proof}
By \eqref{eq:mod} we may choose integers $N_i\to\infty$ for which
$|A(N_i)|$ stays bounded away from zero. Diagonalize over the
positive rationals, using $|A|\le1$. The resulting limit satisfies
\eqref{eq:lip} on the rationals and hence extends continuously to
$(0,\infty)$. For a real $u>0$ and a rational $v>0$,
\[
 |A(N_i/u)-F(u)|\le4|\log(u/v)|+|A(N_i/v)-F(v)|.
\]
First let $i\to\infty$ and then $v\to u$ to obtain convergence at $u$.

Fix $u>0$ and a finite set $P$ of primes. Put $Q=\prod_{p\in P}p$
and $M=Q\lfloor N_i/(uQ)\rfloor$. For large $i$ take $T$ uniform
on $\{1,\ldots,M\}$ and set
\[
              B=\lambda(T),\qquad X_p=p\one_{\{p\mid T\}}-1 .
\]
The choice of $M$ makes the residue classes modulo $Q$ exactly
uniform. The Chinese remainder theorem gives
\[
 \E X_p=0,\qquad \E X_p^2=p-1,\qquad
 \E(X_pX_q)=0\quad(p\ne q).
\]
Since $\lambda(pm)=-\lambda(m)$, we have
\[
 \E\big((B-\E B)X_p\big)
       =\frac{p}{M}\sum_{m\le M/p}\lambda(pm)-A(M)
       =-A(M/p)-A(M).
\]
Apply Bessel's inequality to $B-\E B$ and the orthonormal family
$X_p/\sqrt{p-1}$, $p\in P$. This gives
\[
         \sum_{p\in P}\frac{|A(M/p)+A(M)|^2}{p-1}
                      \le 1-|A(M)|^2 .
\]
As $i\to\infty$, $M/(N_i/u)\to1$, so \eqref{eq:mod} permits passage
to the limit. Taking the supremum over finite $P$ gives
\eqref{eq:bessel}.
\end{proof}

\begin{proposition}[Random periods]\label{prop:period}
Let $F:(0,\infty)\to\R$ satisfy \eqref{eq:lip} and suppose that
\begin{equation}\label{eq:finite}
       \sum_{p\in\Primes}\frac{|F(pu)+F(u)|^2}{p}<\infty
                        \qquad(u\in\Q_{>0}).
\end{equation}
For every oracle $Z$ there is a $d\in(1,2)$ such that $d-1$ is
Martin-L\"of random relative to $Z$ and
$F(du)=F(u)$ for all $u>0$. Consequently $F$ vanishes identically.
\end{proposition}

\begin{proof}
Fix $Z$, enumerate $\Q_{>0}$ as $u_1,u_2,\ldots$, and put
\[
 G_k=\{p\in\Primes: |F(pu_i)+F(u_i)|\le1/k
                              \text{ for }1\le i\le k\}.
\]
Each $G_k$ satisfies \eqref{eq:deletion}, since
\[
   \sum_{p\in\Primes\setminus G_k}\frac1p
       \le k^2\sum_{i=1}^k\sum_{p\in\Primes}
                          \frac{|F(pu_i)+F(u_i)|^2}{p}<\infty .
\]
By Lemma~\ref{lem:select}, choose increasing indices $j_k\ge2k$ and
primes $p_k<q_k$ in $G_k\cap\Primes_{j_k}$ such that, for
$Y_k=Y_{p_k,q_k}$,
\[
              K^Z(Y_k\res m)\ge m-c\qquad(1\le m\le k).
\]
Pass to a subsequence converging in Cantor space to $Y$. Each
fixed prefix is eventually constant along the subsequence, so
$K^Z(Y\res m)\ge m-c$ for every $m$. Thus $Y$ is random relative
to $Z$. In particular $d=1+\val(Y)$ belongs to $(1,2)$, and
$d_k=q_k/p_k\to d$ along this subsequence.

For either $s_k=p_k$ or $s_k=q_k$ we have
$F(s_k u)+F(u)\to0$ at each positive rational $u$. Replacing $u$
by $v$ changes this sum by at most $4|\log(u/v)|$, uniformly in
$k$. The same convergence therefore holds at every real $u>0$.
In particular we may use it at $du$. Since
\[
 |F(p_kdu)-F(q_ku)|\le2|\log(d/d_k)|\longrightarrow0 ,
\]
it follows that $-F(du)=-F(u)$. This proves the assertion about $d$.

Obtain a first period $d$ with the empty oracle. Now take the binary
expansion of $d-1$ as the oracle and obtain a second period $e$.
If $\log e/\log d=a/b$ for positive integers $a,b$, then
$e=d^{a/b}$ is computable as a real from this oracle. Since $e-1$
is nondyadic, successive rational approximations determine each of
its binary digits. This contradicts randomness relative to the oracle.

The function $t\mapsto F(\exp t)$ has every integer combination of
$\log d$ and $\log e$ as a period. Irrationality of their ratio gives
nonzero such combinations arbitrarily close to zero, by applying
the pigeonhole principle to fractional parts of multiples of the
ratio. Integer multiples of these small periods approximate every
real number. Continuity now makes $F$ constant. If $F=b_0$,
\eqref{eq:finite} gives $4b_0^2\sum_p1/p<\infty$, whence $b_0=0$
by \eqref{eq:euler}.
\end{proof}

\begin{remark}
The oracle in Proposition~\ref{prop:period} may be chosen after $F$
has been fixed. The proof requires no effective procedure for taking
the subsequence or computing $F$. For constancy alone, one could
also exclude a finite set of candidate periods by covering it with
short intervals and using Lemma~\ref{lem:sieve}. The complexity
argument gives simultaneous control of the prefixes of the
approximating ratios.
\end{remark}

Since \eqref{eq:bessel} implies \eqref{eq:finite}, the two
propositions rule out $F(1)\ne0$. Removing the interpolation changes
$S(x)$ by at most one. We have proved
\begin{equation}\label{eq:L}
                        L(x):=\sum_{n\le x}\lambda(n)=o(x).
\end{equation}

\section{From Liouville cancellation to prime counting}\label{sec:conversion}

We give the classical reduction for completeness. For the passage
from $\lambda$ to $\mu$ see Diamond \cite[\S10, p.~582]{Diamond}.
For the divisor-sum argument below compare Tao
\cite[proof of Theorem~58, in particular (69)]{Tao1}.

\begin{proof}[Proof of Theorem~\ref{thm:pnt}]
Write $M(x)=\sum_{n\le x}\mu(n)$. Checking at prime powers gives
\[
 \mu(n)=\sum_{d^2\mid n}\mu(d)\lambda(n/d^2),\qquad
 M(x)=\sum_{d\le\sqrt x}\mu(d)L(x/d^2).
\]
After division by $x$, each fixed term tends to zero by \eqref{eq:L}
and the tail for $d>D$ is bounded in absolute value by
$\sum_{d>D}d^{-2}$. Hence $M(x)=o(x)$.

Let $\tau$ be the divisor function and $\gamma$ Euler's constant.
Set $g(n)=\log n-\tau(n)+2\gamma$ and $B(y)=\sum_{n\le y}g(n)$.
Integral comparison gives
$\sum_{n\le y}\log n=y\log y-y+O(\log(2y))$ for $y\ge1$.
Counting lattice points under the hyperbola, with $r=\lfloor\sqrt y\rfloor$,
gives
\[
 \sum_{n\le y}\tau(n)
    =2\sum_{a\le r}\lfloor y/a\rfloor-r^2
    =y\log y+(2\gamma-1)y+O(\sqrt y),
\]
using $\sum_{a\le r}1/a=\log r+\gamma+O(1/r)$. Thus $B(y)=O(\sqrt y)$.

Write $*$ for Dirichlet convolution, $\one$ for the constant
function one and $\mathbf e$ for the convolution identity.
The von Mangoldt function $\Lambda$ equals $\log p$ at prime powers
$p^\ell$, $\ell\ge1$, and zero elsewhere. Since
$\one*\Lambda=\log$ and $\tau=\one*\one$, we obtain
\[
 \mu*g=\Lambda-\one+2\gamma\mathbf e,\qquad
 \psi(x):=\sum_{n\le x}\Lambda(n)
       =\lfloor x\rfloor-2\gamma+\sum_{d\le x}\mu(d)B(x/d).
\]
Fix an integer $R\ge2$. For $d\le x/R$ we use the bound on $B$ to get
\[
 \left|\sum_{d\le x/R}\mu(d)B(x/d)\right|
     \ll\sqrt x\sum_{d\le x/R}d^{-1/2}\ll x/\sqrt R.
\]
For the other terms, reversing the order of summation gives
\[
 \sum_{x/R<d\le x}\mu(d)B(x/d)
      =\sum_{n<R}g(n)\big(M(x/n)-M(x/R)\big)=o_R(x).
\]
Letting $x\to\infty$ and then $R\to\infty$ yields $\psi(x)\sim x$.

Finally $\vartheta(x)=\sum_{p\le x}\log p$ satisfies
$0\le\psi(x)-\vartheta(x)\le\sqrt x\log x$, by grouping higher
prime powers according to their base. Thus $\vartheta(x)\sim x$.
For $0<a<1$, splitting the primes at $x^a$ gives
\[
       \frac{\vartheta(x)}{\log x}\le\pi(x)
                       \le x^a+\frac{\vartheta(x)}{a\log x}.
\]
Divide by $x/\log x$, let $x\to\infty$, and then let $a\uparrow1$.
\end{proof}

\section{How many bits with one denominator per block?}\label{sec:fixed}

Lemma~\ref{lem:select} uses only the first $\lfloor j/2\rfloor$
bits. We now keep the same choice of denominator and ask for
$j+h_j$ bits. The cost of the extra bits leads to an exact criterion.

\begin{theorem}\label{thm:fixed}
Let $G$ satisfy \eqref{eq:deletion}, put $G_j=G\cap\Primes_j$,
and take $p_j=\min G_j$ whenever $G_j\ne\varnothing$.
Let $(h_j)_{j\ge2}$ be any nondecreasing sequence of nonnegative
integers. The following are equivalent.
\begin{enumerate}
\item\label{it:div} $\displaystyle\sum_{j\ge2}\frac{2^{-h_j}}{j}=\infty$.
\item\label{it:rand} There exists $c$ such that for every oracle $Z$
there are infinitely many $j$ for which some $q\in G_j$, $q>p_j$,
satisfies
\[
             K^Z(Y_{p_j,q}\res m)\ge m-c
                    \qquad(1\le m\le j+h_j).
\]
\end{enumerate}
In the divergent case $c$ can be chosen independently of $G$ and
$(h_j)$. In the convergent case a single oracle defeats every $c$.
\end{theorem}

\begin{proof}
Assume condition~\eqref{it:div}. Set $w_j=2^{-h_j}$ and
$H_J=\sum_{j=2}^J w_j/j$. Partial summation of \eqref{eq:mass} with
the nonincreasing weights $w_j$ gives
\begin{equation}\label{eq:weighted}
 \sum_{j=2}^J w_j\sum_{\substack{q\in G_j\\q>p_j}}\frac1q
                                \ge H_J-O_G(1).
\end{equation}
Here empty blocks contribute zero and omitting $p_j$ costs at most
$\sum_j2^{-j}$. To see the partial summation explicitly, the partial
sums $S_J$ of the unweighted block masses minus $1/j$ are bounded
below by $-C_G$. Their weighted sum of increments is
$w_JS_J+\sum_{j=2}^{J-1}(w_j-w_{j+1})S_j\ge-C_G$.

Fix $Z$ and use \eqref{eq:bad} with $K_*=K^Z$. The same numbers
$a_m$ apply at every scale. For $m\le j$ a prefix confines $q$ to
an interval of length $p_j2^{-m}\ge 2^{j-m}$. By
Lemma~\ref{lem:sieve} the reciprocal sum lost to bad prefixes of
length $m$ is at most
\[
                           \frac{C a_m}{1+j-m}.
\]
Set $w_1=1$. Since $w_j\le w_{1+j-m}$, the total weighted loss of
this kind through block $J$ is at most
\begin{equation}\label{eq:loss}
 C\sum_{m=1}^J a_m
        \sum_{j=\max(2,m)}^J\frac{w_j}{1+j-m}
                       \le C2^{-c}(1+H_J).
\end{equation}

For $j<m\le j+h_j$ each prefix confines $q$ to an interval of
length less than one. The weighted loss for this pair $(j,m)$
is at most $w_j2^{-j}|\mathcal B_m|=2^{m-j-h_j}a_m$.
For fixed $m$, the integers $j+h_j$ increase strictly and are at
least $m$ in this sum. Hence
\[
           \sum_{j:\,j<m\le j+h_j}2^{m-j-h_j}\le2 .
\]
The total additional loss is at most $2^{1-c}$. Choose $c$ with
$C2^{-c}<1/2$. By \eqref{eq:weighted} and \eqref{eq:loss} the
surviving weighted sum diverges. This proves condition~\eqref{it:rand}.

Conversely, suppose the series converges. Choose integers
$0\le t_j\le j$ tending to infinity so slowly that
\[
                     \sum_{j\ge2}2^{t_j-h_j}/j<\infty.
\]
Indeed, choose strictly increasing $J_\ell\ge\ell$ with
$\sum_{j\ge J_\ell}2^{-h_j}/j\le4^{-\ell}$. Put $t_j=0$ before $J_1$
and $t_j=\ell$ on $[J_\ell,J_{\ell+1})$. The contribution of this
block to the new series is at most $2^{-\ell}$.
By Lemma~\ref{lem:sieve} there are $O(2^j/j)$ possible numerators
in block $j$. For each eligible pair $(p_j,q)$ request a description
of $Y_{p_j,q}\res(j+h_j)$ of length $j+h_j-t_j+B$. The total
Kraft weight is
\[
                   \ll 2^{-B}\sum_{j\ge2}2^{t_j-h_j}/j,
\]
so a fixed integer $B$ makes it at most one. Kraft's theorem
\cite[Proposition~2.2.14]{Nies} supplies a prefix-free code.

Choose an oracle $Z$ coding the graph of the resulting decoding
map. A fixed oracle machine can enumerate the graph and retain a
pair only if its input is incomparable with all previously retained
inputs. This makes its domain prefix-free for every oracle and
preserves every codeword for the chosen $Z$. Thus, uniformly in $q$,
\[
          K^Z(Y_{p_j,q}\res(j+h_j))\le j+h_j-t_j+O(1).
\]
Since $t_j\to\infty$, condition~\eqref{it:rand} fails already for
$m=j+h_j$.
\end{proof}

For example, $h_j=\lfloor\log_2\log_2 j\rfloor$ is admissible.
For any fixed $\eps>0$, replacing this by
$\lfloor(1+\eps)\log_2\log_2 j\rfloor$ makes the series converge.
The criterion remains the same if $c$ is allowed to depend on $Z$, since one oracle suffices in the converse. Neither
the sequence $(h_j)$ nor the choice of denominators needs to be
computable.

\section{When both primes vary}\label{sec:both}

We next condition on the block index $j$. This removes the cost
of specifying the scale. Write $\mathcal R_j$ for the set of pairs
$(p,q)$ with $p,q\in\Primes_j$ and $p<q$.

\begin{theorem}\label{thm:both}
Let $0<\delta,\eps<1$. There are integers $c$ and $j_0$ such that,
for every $j\ge j_0$ and every oracle $Z$, at least a proportion
$1-\eps$ of $\mathcal R_j$ satisfies both
\begin{align}
 K^Z(Y_{p,q}\res m\mid j)&\ge m-c
       &&(1\le m\le\lfloor(2-\delta)j\rfloor),\label{eq:long}\\
 K^Z(Y_{p,q}\res 2j\mid j)&\ge 2j-2\log_2 j-c .\label{eq:end}
\end{align}
The bound in \eqref{eq:end} is optimal up to an additive constant.
\end{theorem}

The main point is to control unions of very short intervals.
For $m\ge j+1$ a prefix can leave at most one numerator for each
denominator, so the one-dimensional interval estimate no longer
gives a logarithmic saving. We average over an interval of slopes and apply the sieve to
both variables. A variance bound makes the error independent of the
number of component intervals.

\begin{lemma}\label{lem:variance}
Let $N\ge1$ be real and $0<\eta<1/2$. Write $\|v\|$ for the distance
from $v$ to the nearest integer and put
\[
 T(y)=\sum_{N\le n<2N}\one_{\{\|ny\|\le\eta\}},\qquad
 \overline T=\int_0^1 T(y)\,dy .
\]
Then
\[
 \overline T=2\eta\big(N+O(1)\big),\qquad
 \int_0^1|T(y)-\overline T|^2\,dy\ll\eta N\log(2N).
\]
\end{lemma}

\begin{proof}
For uniform $y\in[0,1)$ each fractional part $\{ny\}$ is uniform.
For $m\le n$, write $y=(a+t)/n$, where $a$ is uniform on
$\{0,\ldots,n-1\}$ and $t$ is independently uniform on $[0,1)$.
For fixed $t$, $\{my\}$ is uniform on a translate modulo one of
the grid of $n/\gcd(m,n)$ equally spaced points. The proportion
of these points in the arc $\|v\|\le\eta$ differs from $2\eta$
by $O(\gcd(m,n)/n)$. Integrating over $\|t\|\le\eta$ bounds the
absolute covariance of the two indicators by
$O(\eta\gcd(m,n)/n)$. The result follows on summing, since
\[
 \sum_{m\le n}\gcd(m,n)=\sum_{d\mid n}\varphi(d)\frac nd
       \le n\tau(n),\qquad
 \sum_{n\le2N}\tau(n)\le 2N\sum_{d\le2N}\frac1d .
 \qedhere
\]
\end{proof}

\begin{proposition}\label{prop:cells}
Fix $0<\delta<1$. Let $X=2^j$, $k=\lfloor(2-\delta)j\rfloor$
and $\Delta=2^{-k}$. For every union $E\subseteq[1,2)$ of half-open
dyadic intervals of length $\Delta$, with $|E|$ denoting its length,
\begin{equation}\label{eq:cells}
 \#\{(p,q)\in\mathcal R_j:q/p\in E\}
 \ll_\delta |E|\frac{X^2}{\log^2 X}
             + X^{2-\delta/4}\sqrt{|E|\log X}.
\end{equation}
\end{proposition}

\begin{proof}
Take $D=\lfloor X^{\delta/32}\rfloor$ and use the weights in
\eqref{eq:weight}. We may assume $j$ large enough that $D\ge2$
and $2X\Delta<1/2$. If $q/p$ lies in one of the intervals, then
$|q-\alpha p|\le2X\Delta$ throughout that interval. Since
$P_D(p)=P_D(q)=1$, the left side of \eqref{eq:cells} is at most
\begin{equation}\label{eq:major}
 \frac1\Delta\int_E
 \sum_{\substack{X\le a<2X\\ b\in\mathbb Z}}
 P_D(a)P_D(b)\one_{\{|b-\alpha a|\le2X\Delta\}}\,d\alpha .
\end{equation}

For $r,s\le D^2$ let $U_{r,s}(\alpha)$ count the integer pairs
in this strip with $r\mid a$ and $s\mid b$, without weights.
Writing $a=rn$, there is at most one possible multiple $b$ of $s$.
Consequently
\[
 U_{r,s}(\alpha)=T(\alpha r/s),\qquad
 N=X/r,\qquad \eta=2X\Delta/s
\]
in the notation of Lemma~\ref{lem:variance}. The change of variables
$y=\alpha r/s$ and periodicity give
\begin{align*}
 \int_1^2|U_{r,s}(\alpha)-\overline T|^2\,d\alpha
 &\le (1+s/r)\int_0^1|T(y)-\overline T|^2\,dy\\
 &\ll (1+s/r)\frac{X^2\Delta\log X}{rs}
 \ll X^2\Delta\log X .
\end{align*}
Thus Cauchy--Schwarz yields, uniformly in $r,s$,
\begin{equation}\label{eq:avg}
 \int_E U_{r,s}(\alpha)\,d\alpha
    =\frac{4|E|X^2\Delta}{rs}
     +O\big(X\sqrt{|E|\Delta\log X}\big).
\end{equation}
The rounding error $O(|E|X\Delta/s)$ in $|E|\overline T$ is
absorbed here.

Expand the two squares in \eqref{eq:major}. The divisors are
$r=[d_1,d_2]$ and $s=[d_3,d_4]$, with $d_i\le D$.
By \eqref{eq:quad} the main term of \eqref{eq:avg} contributes
$4|E|X^2/G_D^2$ after division by $\Delta$. Since
$(\sum_{d\le D}|b_d|)^4\ll D^8$, the total error is
\[
 \ll D^8X\sqrt{|E|\log X/\Delta}
 \ll X^{2-\delta/4}\sqrt{|E|\log X}.
\]
Now $\log D\gg_\delta\log X$, which proves \eqref{eq:cells}.
\end{proof}

\begin{proof}[Proof of Theorem~\ref{thm:both}]
Theorem~\ref{thm:pnt} gives
$|\Primes_j|\sim X/\log X$, and hence
$|\mathcal R_j|\sim X^2/(2\log^2 X)$. This is the only use of
the prime number theorem in the proof of the proportion estimate.

Apply \eqref{eq:bad} with $K_*=K^Z(\,\cdot\mid j)$. Translate the
binary intervals of all bad prefixes of lengths at most $k$ by one
and take their union $E$. It is a union of intervals of length
$\Delta$ with $|E|\le2^{-c}$. By \eqref{eq:cells} the proportion
failing \eqref{eq:long} is $O_\delta(2^{-c})+o_\delta(1)$, uniformly
in $Z$.

For prefixes of length $2j$ the intervals have length $X^{-2}$. Distinct pairs
give distinct reduced fractions, separated by at least $1/(4X^2)$.
Thus each interval contains at most five ratios. By \eqref{eq:kraft}
fewer than $2^{2j-2\log_2 j-c}$ strings can violate \eqref{eq:end},
so the proportion of violating pairs is $O(2^{-c})$. Choose $c$
large enough and then $j_0$ large enough to obtain both conclusions.

Finally, given $j$ one can list $\mathcal R_j$ and read the rank
of a pair in $\lceil\log_2|\mathcal R_j|\rceil$ bits. The rank
determines the first $2j$ bits of the ratio's fractional part.
This gives, for every pair and every oracle,
\[
 K^Z(Y_{p,q}\res 2j\mid j)
              \le 2j-2\log_2 j+O(1).\qedhere
\]
\end{proof}

\section*{Acknowledgment}
The author thanks OpenAI's ChatGPT for assistance in developing
and checking the arguments, locating references, and preparing
the manuscript. The author takes responsibility for its contents.

\end{document}